\documentclass{article}
\usepackage{graphicx} % Required for inserting images
\usepackage{amsmath}
\usepackage{amssymb}
\usepackage{amsthm}
\theoremstyle{plain}
\newtheorem{theorem}{Theorem}[section]
\newtheorem{definition}[theorem]{Definition}
\newtheorem{lemma}[theorem]{Lemma}
\newtheorem{Proposition}[theorem]{Proposition}
\theoremstyle{definition}
\newtheorem{remark}[theorem]{Remark}

\newtheorem{example}[theorem]{Example}
\newtheorem{corollary}[theorem]{Corollary}
\title{\textbf{On Weak Lefschetz Property for Dominance Complexes of Paths and Cycles}

}

\author {Samia Ashraf, Laiba Niab}

\date{}
\begin{document}
\maketitle
\begin{abstract}
The dominance complex $\mathcal{D}(G)$ of a graph $G$ is the Alexander dual of the neighborhood complex
of its complement, and its homology is related to graph invariants such as the
chromatic number. We investigate the Weak Lefschetz Property (WLP) for the Artinian algebra $A_G = A(\mathcal{D}(G))$ associated to the dominance complex of a graph $G$, defined over a field $\mathbb{K}$ of characteristic zero, where $G$ is a path graph $P_n$ or a cycle graph $C_n$. By analyzing the combinatorial face structure of $\mathcal{D}(G)$, we show that the linear multiplication map $\cdot\ell : A_{m-1} \to A_m$ at $m = \lfloor n/2 \rfloor$ fails to have maximal rank for $G=P_n$ with $n \ge 8$ and for $G=C_n$ with $n \ge 10$, implying the failure of the WLP in these cases.
\end{abstract}

\section{Introduction}

A standard graded Artinian algebra $A=\bigoplus_i A_i$ over a field $\mathbb{K}$ has the
\emph{weak Lefschetz property} (WLP) if there is a linear form
$\ell\in A_1$ such that multiplication map $\cdot$$\ell\colon A_i\to A_{i+1}$ has maximal
rank for every $i$, that is, it is either injective or surjective. Such a linear form $\ell$ is called \emph{weak Lefschetz element}. As a consequence, the Hilbert function of $A$ is unimodal. The Lefschetz properties have been studied in several areas, including algebraic geometry, commutative algebra, and combinatorics; see \cite{MiglioreNagel2013}.

For monomial algebras, if $\mathbb{K}$ has
characteristic zero and $A$ is defined by a monomial ideal, then $A$ has the
WLP if and only if $\ell=x_1+\dots+x_n$ is a weak Lefschetz element \cite{MiglioreNagel2013}.
A naturally arising class of monomial algebras consists of the ones associated to simplicial complexes.
A simplicial complex $\Delta$ on $n$
vertices gives rise to the monomial algebra
\[
A(\Delta)=\mathbb{K}[x_1,\dots,x_n]/\bigl(I_\Delta+(x_1^2,\dots,x_n^2)\bigr),
\]
where $I_\Delta$ is its Stanley--Reisner ideal.

In this case, Dao and Nair \cite{DaoNair2024} characterized the WLP of $A(\Delta)$ in terms of the underlying simplicial complex $\Delta$ (specifically in degree 1 and for 2-dimensional pseudomanifolds).
 However, for simplicial complexes of higher dimensions and specific combinatorial origins (such as dominance complexes), determining the WLP at higher critical degrees requires a dedicated structural analysis. For simplicial complexes built from graphs, Nguyen and Tran \cite{NguyenTran2024} investigated the
algebra associated with the independence complex of a graph and settled the WLP for paths, cycles and pan graphs. In that setting, the Hilbert series coincides with the independence polynomial of the graph.

In this paper, we focus on a different simplicial complex associated with
graphs, namely the dominance complex, introduced by Ehrenborg and Hetyei
\cite{EhrenborgHetyei2006}. Matsushita and Wakatsuki \cite{MatsushitaWakatsuki2025}
showed that the dominance complex of a graph is the combinatorial Alexander dual
of the neighborhood complex of its complement. They also established connections
between the homology groups of dominance complexes and graph-theoretic
invariants, such as chromatic numbers, and provided a method for computing their
homology groups using independence complexes. The topology of dominance
complexes has been studied in some detail, but as far as we know their Lefschetz
properties have not. We begin this study with the dominance complexes of paths
and cycles.

A \emph{dominating set} of a graph $G$ is a set $D$ of vertices such that every
vertex of $G$ either belongs to $D$ or has a neighbor in $D$. The
\emph{domination polynomial} of $G$ is $D(G,x)=\sum_j d_j(G)\,x^j$, where
$d_j(G)$ counts the dominating sets of $G$ with exactly $j$ vertices. The
\emph{dominance complex} $\mathcal{D}(G)$ of a graph $G$ on $n$ vertices consists
of the vertex sets $F$ whose complement $V\setminus F$ is a dominating set. Let
$f_{i-1}$ denote the number of $(i-1)$-dimensional faces of $\mathcal{D}(G)$,
that is, the faces with $i$ vertices. Since $F$ is a face precisely when
$V\setminus F$ is dominating, $f_{i-1}=d_{n-i}(G)$. The degree $i$ part of
$A(\mathcal{D}(G))$ has a basis of squarefree monomials, one for each face with
$i$ vertices (see \cite{RagunathanVanTuyl2026}, Theorem~2.4), so its Hilbert
function is
\[
h_i=\dim_{\mathbb{K}}\bigl(A(\mathcal{D}(G))\bigr)_i=f_{i-1}=d_{n-i}(G),
\]
which is the coefficient sequence of the domination polynomial read backwards. For
paths and cycles, the domination polynomial is unimodal by a result of Beaton and Brown
\cite{BeatonBrown2022}, so the Hilbert function of $A_{P_n}=A(\mathcal{D}(P_n))$ and $A_{C_n}=A(\mathcal{D}(C_n))$ are
unimodal, which is a necessary condition for studying WLP.

For small values of $n$, computations in Macaulay2 show that $A_{P_n}$ has the WLP for $n\le 3$ and $n=5$, and fails it for $n=4$ and $6\le n\le 16$. Similar computations for cycles show that $A_{C_n}=A(\mathcal{D}(C_n))$ has the WLP for $n=3,4,5,7$ and fails it for $n=6$ and $8\le n\le 16$. In this paper we prove that the algebra $A_{P_n}=A(\mathcal{D}(P_n))$ fails the WLP for all $n\ge 8$, and that $A_{C_n}$ fails the WLP for all $n\ge 10$. For $m=\lfloor n/2\rfloor$, we show that the degree $m$ component of $A_{P_n}$ has dimension at most that of the degree $m-1$ component, and that multiplication by $\ell=x_1+\cdots+x_n$ from the degree $m-1$ component to the degree $m$ component is not surjective.

For the first assertion, we relate the dimensions to the number of dominating sets and establish the required inequality through a double counting of dominating sets. For the second assertion, we examine the faces of $\mathcal{D}(P_n)$ with $m$ vertices and construct explicitly an element in the degree $m$ component which does not lie in the image. Together, these imply that the multiplication map does not have maximal rank. For cycles we use the same strategy: the non-surjectivity part is unchanged, and the counting part is adapted to the fact that a cycle has no end vertices.

The rest of the paper is organized as follows: In Section~\ref{sec:basic definitions}, we recall the basic definitions, including closed neighborhoods, dominating sets, dominance complexes, paths, and cycles. Section~\ref{sec:structural tools} develops the combinatorial tools for paths: blocks,
gaps, and essential vertices, together with the counting facts we need. Section~\ref{sec:Failure of WLP} presents the main theorem for paths. In  Section~\ref{sec:cycles}, we highlight the structural differences between paths and cycles and establish the failure of the WLP for dominance complexes of cycles.

\section{Basic Definitions}\label{sec:basic definitions}

For the graph-theoretic definitions in this section, we follow the standard
text of West \cite{west2001introduction}.
Let $G=(V,E)$ be a simple finite graph. For a vertex $x\in V$, the closed neighborhood of $x$ is the set $N[x]=\{y \in V \mid xy \in E\}\cup\{x\}$, consisting of $x$ itself and all vertices adjacent to it. A subset $D\subseteq V$ is a dominating set of $G$ if every vertex in $V\setminus D$ is adjacent to at least one vertex of $D$. Equivalently, every vertex either belongs to $D$ or shares an edge with a vertex in $D$.

The dominance complex of $G$, denoted $\mathcal{D}(G)$, is the abstract simplicial complex on $V$ whose faces are all subsets $F\subseteq V$ such that $V\setminus F$ is a dominating set of $G$:
\[
\mathcal{D}(G)=\{F\subseteq V \mid V\setminus F \text{ is a dominating set of } G\}.
\]
Let $S=\mathbb{K}[x_1,\dots,x_n]$ be the polynomial ring over a field $\mathbb{K}$. The Stanley--Reisner ideal $I_{\mathcal{D}(G)}\subset S$ of $\mathcal{D}(G)$ is generated by the square-free monomials corresponding to the minimal non-faces of $\mathcal{D}(G)$. The associated standard graded Artinian algebra is obtained by quotienting out the squares of the variables:
\[
A_{G}=A(\mathcal{D}(G))=\frac{\mathbb{K}[x_1,\dots,x_n]}{I_{\mathcal{D}(G)}+(x_1^2,\dots,x_n^2)}.
\]
\begin{remark}[Hilbert Function and Face Numbers]\label{rem:hilbert}
Let $G$ be a graph on $n$ vertices. The face numbers ($f$-vectors) of the simplicial complex $\mathcal{D}(G)$ are directly tied to the number of dominating sets of $G$. Specifically, counting the faces by the number of vertices they contain gives $f_{i-1}=d_{n-i}(G)$, where $d_j(G)$ denotes the number of dominating sets of size $j$. Consequently, the dimension of the $i$-th graded component of the Artinian algebra $A(\mathcal{D}(G))$, known as the Hilbert function $h_i$, satisfies
\[
h_i=\dim_\mathbb{K} (A_G)_i=f_{i-1}(\mathcal{D}(G))=d_{n-i}(G),
\]
as established by Ragunathan and Van Tuyl
\cite{RagunathanVanTuyl2026}.
\end{remark}

\begin{definition}[Weak Lefschetz Property \cite{HMNW}]
Let $A=\bigoplus_{i\ge 0}A_i$ be a standard graded Artinian $\mathbb{K}$-algebra. We say that $A$ has the \emph{Weak Lefschetz Property} (WLP) if there exists a linear form $\ell\in A_1$ such that the multiplication map $\cdot\ell: A_i\to A_{i+1}$ has maximal rank for every $i\ge 0$. Such an $\ell$ is called a \emph{weak Lefschetz element} of $A$.
\end{definition}

\begin{Proposition} (Proposition 2.2 \cite{MiglioreMiroRoigNagel2010}) \label{prop:wlp-sum}
Let $J\subset S=\mathbb{K}[x_1,\dots,x_n]$ be an Artinian monomial ideal and assume that the field $\mathbb{K}$ is infinite. Then $A = S/J$ has the WLP if and only if
\[
\ell=x_1+x_2+\cdots+x_n
\]
is a weak Lefschetz element of $A$.
\end{Proposition}
 Since $A_{G}=S/\bigl(I_{\mathcal{D}(G)}+(x_1^2,\dots,x_n^2)\bigr)$ is the quotient of $S$ by an Artinian monomial ideal, Proposition~\ref{prop:wlp-sum} reduces the WLP of $A_G$ to checking whether $\cdot\ell: A_i\to A_{i+1}$ has maximal rank for every $i$, where $\ell=x_1+\cdots+x_n$.

The path graph $P_n$ has vertex set $V=\{1,2,\dots,n\}$, with edges joining consecutive vertices, that is, $E=\{\{i,i+1\} \mid 1\le i\le n-1\}$. The \emph{cycle graph} $C_n$ ($n\ge 3$) has vertex set $V=\{1,2,\dots,n\}$ and edge set
\[
E=\{\{i,i+1\}\mid 1\le i\le n-1\}\cup\{\{n,1\}\}.
\]
Unlike the path $P_n$, the cycle $C_n$ has no end vertices: every vertex $x$ has exactly two neighbors, so $N[x]=\{x-1,x,x+1\}$, where the indices are read cyclically (that is, $x-1=n$ when $x=1$, and $x+1=1$ when $x=n$).
\section{Structural Tools: Blocks, Gaps, and Essential Vertices}\label{sec:structural tools}
In this section, we introduce the structural tools used to study dominating sets of the path graph $P_n$. We begin with the definitions of blocks and gaps, and describe the possible shapes of gaps. We then introduce counting parameters and prove the counting facts and size relations that follow from them. Finally, we define essential vertices, give criteria for a vertex to be essential, and describe the different types of essential vertices.

To analyze the internal structure of dominating sets, we partition the path into alternating segments of included and excluded vertices.

\begin{definition}[Blocks and Gaps]\label{def:blocks and gaps}
Let $B$ be a dominating set of the path $P_n$.
\begin{enumerate}
    \item A \textbf{block} of $B$ is a maximal set of consecutive vertices belonging to $B$. A block of size 1 is called isolated, and its vertex is an isolated vertex (i.e., a vertex in $B$ with no neighbor in $B$).
    \item A \textbf{gap} of $B$ is a maximal set of consecutive vertices not belonging to $B$ (i.e., contained in the complement $V(P_n) \setminus B$).
\end{enumerate}
\end{definition}
To better understand the structural properties of dominating sets, we first classify the possible configurations of these gaps as follows:
\begin{lemma}[Shapes of Gaps] \label{lem:shapes of gaps}
Every gap of a dominating set $B$ in $P_n$ is of exactly one of the following three types:
\begin{description}
    \item[\bf Type I:] A single vertex different from $1$ and $n$ (a single gap);
    \item[\bf Type II:] Two consecutive vertices, neither equal to $1$ nor to $n$ (a double gap);
    \item[\bf Type III:] A single vertex equal to $1$ or $n$ (a missing end vertex).
\end{description}
\end{lemma}

\begin{proof}
Let $\Gamma$ be a gap. Suppose $\lvert\Gamma\rvert\ge 3$, and let $x$ be the second vertex of $\Gamma$. Then
$x-1,x,x+1\in \Gamma$, so $N[x]\cap B=\emptyset$ and $x$ is not dominated, a
contradiction. Hence $\lvert\Gamma\rvert\le 2$.

Suppose $\Gamma$ contains the vertex $1$ and $\lvert\Gamma\rvert=2$. Then $\Gamma=\{1,2\}$, so
$N[1]=\{1,2\}\cap B=\emptyset$ and $1$ is not dominated, a contradiction. The
same argument applies at $n$. Hence a gap containing $1$ or $n$ consists of
that single vertex (Type~(III)), and a gap containing neither has one or two
vertices (Types~(I) and~(II)).
\end{proof}
Using this classification of gaps, we can now introduce quantitative parameters to track the number of components of each type.
Let $t = n - |B|$ be the number of vertices not in $B$, let $s_1$, $s_2$ and $a$ be the numbers of gaps of Types (I), (II) and (III), respectively (so $a \in \{0, 1, 2\}$), and let $b$ be the number of isolated blocks.

With these counting parameters established, we can express the fundamental relationships between the vertices, blocks, and gap types of a dominating set as follows:
\begin{lemma}[Counting facts] \label{lem:counting facts}
For $B$ a dominating set of $P_n$ with parameters $t$, $s_1$, $s_2$ and $a$, $b$  defined above. The  following conditions hold:
\begin{enumerate}
    \item[\textbf{L1}] $t=s_1+2s_2+a$.
%\end{enumerate}
%\begin{enumerate}
    \item[\textbf{L2}] The number of blocks of $B$ is $s_1+s_2+1$.
%\end{enumerate}
%\begin{enumerate}
    \item[\textbf{L3}] $|B|\ \ge\ 2\cdot(\text{number of blocks})-b$.
\end{enumerate}
\end{lemma}

\begin{proof}

\textbf{L1.} Every vertex not in $B$ lies in exactly one gap. By
Lemma~\ref{lem:shapes of gaps}, gaps of types (I), (II), (III) contain vertices $1$, $2$, $1$, respectively. Adding up gives $t=s_1+2s_2+a$.

\textbf{L2.} Walking along the path from $1$ to $n$, blocks and gaps
alternate. Let $g=s_1+s_2+a$ be the number of gaps. If neither end vertex is
missing ($a=0$), the walk begins and ends with a block, so there are $g+1$
blocks. Each missing end vertex means the walk begins (or ends) with a gap
instead, which removes one block. Hence, the number of blocks is
$g+1-a=s_1+s_2+1$.

\textbf{L3.} The block sizes add up to $|B|$. Exactly $b$ blocks have size
$1$, and all others have size at least $2$. Hence
$|B|\ge b+2(\text {number of blocks} - b)= 2 \cdot (\text{number of blocks}) - b$.
\end{proof}
Using these general relations, we can now bound the parameter $t$ and set sizes for specific configurations of $B$:
\begin{remark}[Size relations]\label{remark:size of relations}
\par\noindent\begin{enumerate}
\item[(i)] If $n$ is even and $|B| = \frac{n}{2} + 1$, then $t = \frac{n}{2} - 1$ and $|B| = t + 2$.
    \item[(ii)] If $n$ is odd and $|B| = \frac{n+3}{2}$, then $t = \frac{n-3}{2}$ and $|B| = t + 3$.
\end{enumerate}
\end{remark}

\begin{remark}
If every gap is a single gap in the middle, then $s_2 = a = 0$ and Lemma~\ref{lem:counting facts}(L1) reads $t = s_1$. For instance, for $n = 7$ and $B = \{1, 2, 4, 6, 7\}$ the gaps are $\{3\}$ and $\{5\}$, so $s_1 = 2 = t$.
\end{remark}
Having analyzed the gap structures, we now look at which vertices are essential for maintaining the dominating property.
\begin{definition}[Essential Vertices]\label{def:essential vertices}
 A vertex $v$ in a dominating set $B$ is called \textbf{essential} if $B \setminus \{v\}$ is not a dominating set of $P_n$. We denote the number of essential vertices of $B$ by $e(B)$.
\end{definition}
To determine whether a vertex is essential, we use the following criterion:
\begin{lemma}[Criterion for Essential Vertices]\label{lem:criterion for essential vertices}
Let $v \in B$. If there exists a vertex $u$ such that $N[u] \cap B = \{v\}$, then $v$ is essential.
\end{lemma}

\begin{proof}
Since $N[u] \cap B = \{v\}$, removing $v$ yields $N[u] \cap (B \setminus \{v\}) = \emptyset$. Hence, $u$ is not dominated by $B \setminus \{v\}$, confirming that $B \setminus \{v\}$ is not a dominating set.
\end{proof}
Using this criterion, we can describe exactly which vertices of $B$ are essential:
\begin{lemma}[Three Kinds of Essential Vertices]\label{lem:three kind of essential vertices}
Let $B$ be a dominating set of $P_n$. The essential vertices of $B$ are exactly
the following vertices:
\begin{enumerate}
\item \textbf{Isolated vertices:} the vertices $v\in B$ with no neighbor in $B$.
\item \textbf{Vertices next to a double gap:} the vertices $w-1$ and $w+2$ for
every gap $\{w,w+1\}$ of Type (II); both belong to $B$.
\item \textbf{Vertices next to a missing end vertex:} the vertex $2\in B$ if
$1\notin B$ and the vertex $n-1\in B$ if $n\notin B$.
\end{enumerate}
\end{lemma}
\begin{proof}
This follows directly from the Lemma~\ref{lem:criterion for essential vertices}.
\end{proof}
Building on these essential vertex properties, we obtain the following bounds for $e(B)$:
\begin{corollary}\label{cor:bounds}
Let $B$ be a dominating set of $P_n$ with $n \ge 4$, and let $b$, $s_2$ and $a$ be the parameters defined above. Then
\begin{enumerate}
    \item[(i)] $e(B) \ge b$.
    \item[(ii)] If $s_2 \ge 1$, then $e(B) \ge 2$.
    \item[(iii)] If $a \ge 1$, then $e(B) \ge 1$. If $a = 2$, then $e(B) \ge 2$.
    \item[(iv)] If $e(B) = 0$, then $b = 0$, $s_2 = 0$, and $a = 0$.
\end{enumerate}
\end{corollary}
\begin{proof}
(i) Different isolated blocks give different isolated vertices, each essential according to Lemma~\ref{lem:three kind of essential vertices}(1). (ii) A double gap $\{w, w+1\}$ gives the two different vertices $w-1$ and $w+2$, both essential by Lemma~\ref{lem:three kind of essential vertices} (2). (iii) If $1 \notin B$ or $n \notin B$, then $2$ or $n-1$ is essential according to Lemma~\ref{lem:three kind of essential vertices} (3). If $a = 2$, both $2$ and $n-1$ are essential and $2 \neq n-1$ because $n \ge 4$. (iv) Follows from (i), (ii), and (iii).
\end{proof}
\section{Failure of Weak Lefschetz Property for Dominance Complexes of Paths}\label{sec:Failure of WLP}
In this section, we apply our structural results regarding dominating sets and essential vertices to investigate the Weak Lefschetz Property for the Artinian algebra $A_{P_n} = A(\mathcal{D}(P_n))$. Specifically, by analyzing the dimensions of the graded components $A_i$ of $A_{P_n}$,  and utilizing our lower bounds on the number of essential vertices, we demonstrate that the linear multiplication map fails to achieve maximal rank.

The following Key lemma provides the crucial essential-vertex counting estimates needed to analyze the rank of the linear multiplication map.
\begin{lemma}[Key Lemma]\label{lem:key lemma}
Let $B$ be a dominating set of $P_n$ and let $e(B)$ denote the number of essential vertices of $B$.
\begin{enumerate}
    \item[(i)] If $n \ge 8$ is even and $|B| = \frac{n}{2} + 1$, then $e(B) \ge 1$.
    \item[(ii)] If $n \ge 13$ is odd and $|B| = \frac{n+3}{2}$, then $e(B) \ge 2$.
\end{enumerate}
\end{lemma}
\begin{proof}
\item \textbf{(i)} Let $n \ge 8$ be even and let $B$ be a dominating set with $|B| = \frac{n}{2} + 1$. By Remark~\ref{remark:size of relations} (i), $t = \frac{n}{2} - 1 \ge 3$ and $|B| = t + 2$.

Suppose for contradiction, that $e(B) = 0$. By Corollary~\ref{cor:bounds} (iv), $b = 0$, $s_2 = 0$ and $a = 0$. Then L1 gives $t = s_1$, L2 gives the result that the number of blocks is $s_1 + 1 = t + 1$, and L3, with $b = 0$, gives $|B| \ge 2(t + 1) = 2t + 2$.

Since $|B| = t + 2$, we get $t + 2 \ge 2t + 2$, that is, $t \le 0$. This contradicts $t \ge 3$. Hence $e(B) \ge 1$.
\item\textbf{(ii)} Let $n \ge 13$ be odd and let $B$ be a dominating set with $|B| = \frac{n+3}{2}$. By Remark \ref{remark:size of relations} (ii), $t = \frac{n-3}{2} \ge 5$ and $|B| = t + 3$.

We suppose on contrary, that $e(B) \le 1$. We have $s_2 = 0$ (since $s_2 \ge 1$ would give $e(B) \ge 2$ by Corollary ~\ref{cor:bounds}(ii)), $a \le 1$ (since $a = 2$ would give $e(B) \ge 2$ by Corollary ~\ref{cor:bounds} (iii)), and $b \le e(B) \le 1$, by Corollary ~\ref{cor:bounds} (i).

Since $s_2 = 0$, L1 gives $t = s_1 + a$, L2 gives that the number of blocks is $s_1 + 1$, and L3 gives $|B| \ge 2(s_1 + 1) - b$.

Using $|B| = t + 3 = s_1 + a + 3$, we obtain
\[ s_1 + a + 3 \ge 2s_1 + 2 - b, \quad \text{i.e.} \quad b \ge s_1 - a - 1. \]
Since $s_1 = t - a$, this reads $b \ge t - 2a - 1$. As $a \le 1$,
\begin{equation}\label{eq:bbound}
b\;\ge\;t-3\;\ge\;2 ,
\end{equation}
because $t \ge 5$. This contradicts $b \le 1$. Hence $e(B) \ge 2$.
\end{proof}
The following example demonstrates the conclusions of Lemma~\ref{lem:key lemma} on an explicit dominating set.
\begin{example}
For $n = 8$, we have $|B| = 5$ and $t = 3$. Take $B = \{1, 2, 4, 6, 8\}$:
\[ \ B \ B \cdot \ B  \cdot \ B  \cdot \ B \]
All three gaps are single, so $s_1 = 3 = t$ and there are 4 blocks, but $B$ has only 5 vertices. So, at least three blocks are isolated; indeed, $4, 6, 8$ are isolated vertices and are essential, so $e(B) = 3 \ge 1$.
\end{example}

It is natural to wonder whether the restriction $n \ge 13$ in Lemma~\ref{lem:key lemma} (ii) is strictly necessary, or if it can be relaxed for smaller odd values of $n$. We address this in the following remark:
\begin{remark}
The proof of Lemma~\ref{lem:key lemma} (ii) is valid for every odd $n \ge 9$ up to inequality (1). The only place where $n \ge 13$ is used is the last step: a contradiction arises only if the lower bound $b \ge t - 3$ exceeds the upper bound $b \le 1$.
\begin{center}
\begin{tabular}{|c|c|c|c|c|}
\hline
$n$ & $t$ & counting gives & assumed & result \\ \hline
9 & 3 & $b \ge 0$ & $b \le 1$ & consistent \\ \hline
11 & 4 & $b \ge 1$ & $b \le 1$ & consistent ($b = 1$) \\ \hline
13 & 5 & $b \ge 2$ & $b \le 1$ & \textbf{contradiction} \\ \hline
\end{tabular}
\end{center}
In fact, part (ii) of Lemma~\ref{lem:key lemma} is false for $n = 9$ and $n = 11$, because there are sets with exactly one essential vertex:
\begin{itemize}
    \item $n = 9$, $B = \{2, 3, 5, 6, 8, 9\}$, that is, $\cdot \ B \ B \ \cdot \ B \ B \ \cdot \ B \ B$. Only vertex $2$ is essential (Lemma~\ref{lem:three kind of essential vertices}(3)); removing any other vertex leaves every vertex dominated. Thus, $e(B) = 1$.
    \item $n = 11$, $B = \{2, 4, 5, 7, 8, 10, 11\}$, that is, $\cdot \ B \ \cdot \ B \ B \ \cdot \ B \ B \ \cdot \ B \ B$. Vertex $2$ is isolated and also next to the missing vertex $1$, so two of the three kinds (Lemma~\ref{lem:three kind of essential vertices}) name the same vertex. Only vertex $2$ is essential, so $e(B) = 1$.
\end{itemize}
Therefore, the cases $n = 9$ and $n = 11$ are treated separately in Proposition~\ref{prop:dimension inequality}.
\end{remark}
Having settled the structural properties of dominating sets and their essential vertices, we now apply these bounds to analyze the dimensions of the graded pieces $A_i$ of $A_{P_n}$.
\begin{Proposition}\label{prop:dimension inequality}
Let $n \ge 8$ and $m = \lfloor n/2 \rfloor$. Then $\dim_\mathbb{K} A_m \le \dim_\mathbb{K} A_{m-1}$.
\end{Proposition}
\begin{proof}
Let $c=\lceil n/2\rceil$ and let $d_j$ denote the number of dominating sets with $j$ vertices in $P_n$. By Remark~\ref{rem:hilbert}, $h_i= \dim_{\mathbb{K}} (A_{P_n})_i = d_{n-i}$.
Since $m=\lfloor n/2\rfloor$, we have $n-m=\lceil n/2\rceil=c$, so
\[
\dim_\mathbb{K} A_m=h_m=d_{n-m}=d_c,\qquad \dim_\mathbb{K} A_{m-1}=h_{m-1}=d_{n-(m-1)}=d_{c+1}.
\]
Hence, the statement is equivalent to
\begin{equation}\label{eq:goal}
d_c\le d_{c+1}.
\end{equation}
We prove \eqref{eq:goal} by counting pairs of dominating sets in two ways.\\
Count pairs $(A, B)$, where $A$ is a dominating set of size $c$, and $B = A \cup \{v\}$ with $v \notin A$. ($B$ is a dominating set of size $c+1$ because any superset of a dominating set that is formed by adding vertices of the same graph is also a dominating set).
    \item \textbf{Counting from $A$:} We start by picking a dominating set $A$ of size $c$. There are $d_c$ such sets. As there are $n-c$ vertices which are not in $A$ and choosing any one of these gives a valid pair $(A , B)$ and the total number of such pairs is ${(n-c) \cdot d_c}$
    \item \textbf{Counting from $B$:} Alternatively, consider a dominating set $B$ of size $c+1$. A pair $(B\setminus\left\{v\right\} , B)$ is valid if and only if the removed subset $B \setminus \left\{v\right\}$ is also a dominating set.
Recall that a vertex $v \in B$ is defined to be essential for $B$ if removing $v$ makes $B \setminus \{v\}$ a non dominating set. If a dominating set $B$ has $e(B)$ essential vertices, then removing any of those $e(B)$ vertices leaves an undominated vertex, so those pairs are invalid.
     Thus, $B$ can be formed from exactly $\lvert  B \rvert - e(B)$ valid subsets $A = B \setminus \left\{v\right\}$.
Therefore, the total number of pairs counted by this way are $\sum_B (|B| - e(B))$.

Since both counting perspectives are simply two different ways of counting the exact same collection of valid pairs $(A , B)$ of dominating sets, their total sum must be equal
\begin{align}
{(n-c) \cdot d_c =\sum_B (|B| - e(B))}.
\end{align}
Now let $e_{\min}=\min_B e(B)$ denote the minimum number of essential vertices across all dominating sets $B$ of size $c+1$. As each set $B$ has at least $e_{min}$ essential vertices, the number of valid removals $(\lvert B\rvert-e(B))$ is always less than or equal to $(\lvert B \rvert-e_{min})$. Thus
$\sum_B (\lvert B\rvert -e(B)) \le \sum_B (\lvert B \rvert -e_{min})$.
Combining our equality (3) with this upper bound yields our core counting inequality:
\begin{align}
    (n-c) \cdot d_c \le \sum_B (\lvert B\rvert - e_{min})
\end{align}
Since $|B| = c+1$ is a fixed size for every $B$, the term $|B|-e_{min} = c+1 - e_{min}$ is constant. Summing it over all $d_{c+1}$ dominating sets gives
\begin{align}
 (n-c)\cdot d_c \le (c+1-e_{min}) \cdot d_{c+1}
\end{align}
We claim that, under the hypotheses of the proposition,
\[
c + 1 - e_{\min} \le n - c.
\tag{6}
\]

\textbf{Case 1: $n$ is even.} For $n \ge 8$, $c = \frac{n}{2}$, hence $n - c = \frac{n}{2} = c$. Since $e_{\min} \ge 1$ (by Part (i) of the Key Lemma~\ref{lem:key lemma} for $n \ge 8$), $c + 1 - e_{\min} \le c = n - c.$

\textbf{Case 2: $n$ is odd.} For $n \ge 13$, $c = \frac{n+1}{2}$, hence
$n - c = n - \frac{n+1}{2} = \frac{n+1}{2} - 1 = c - 1.$
Since $e_{\min} \ge 2$ (by Part (ii) of the Key Lemma~\ref{lem:key lemma} for $n \ge 13$),
\[
c + 1 - e_{\min} \le c + 1 - 2 = c - 1 = n - c.
\]
Thus in both cases, inequality (6) holds. Because $d_{c+1} \ge 0$, multiplying (6) by $d_{c+1}$ gives
$(c + 1 - e_{\min}) d_{c+1} \le (n - c) d_{c+1}.$
Combining this with inequality (5) yields $(n - c) d_c \le (n - c) d_{c+1}$.
As $n - c > 0$, So we get $d_c \le d_{c+1}.$

\textbf{Case 3: $n = 9$ or $n = 11$}. The general bound of the Key Lemma~\ref{lem:key lemma} does not apply. A direct computation of the domination polynomials whose coefficients are the numbers $d_j$, gives
\begin{align*}
    D(P_9, x) &= x^3 + 22x^4 + 61x^5 + 65x^6 + 34x^7 + 9x^8 + x^9, \\
    D(P_{11}, x) &= 5x^4 + 61x^5 + 171x^6 + 211x^7 + 140x^8 + 53x^9 + 11x^{10} + x^{11}.
\end{align*}
For $n = 9$, we have $c = 5$, and $d_5 = 61 \le 65 = d_6$. For $n = 11$, we have $c = 6$, and $d_6 = 171 \le 211 = d_7$. Thus, $d_c \le d_{c+1}$ holds directly.
This completes the proof of the dimension inequality. \medskip
\end{proof}
Now it remains to demonstrate that the linear multiplication map $\cdot\ell : A_{m-1} \to A_m$ fails to be surjective. To show that a target monomial cannot lie in the image of $\cdot\ell$, we introduce the notion of pairs and special sets:
\begin{definition}[Pairs and Special Sets]\label{def:pairs and special set}
For $j = 1, \dots , m$ let $M_j = \{2j-1,2j\}$. A set $F \subseteq [n]$ is special if $F \subseteq M_1 \cup \cdots \cup M_m$ and $|F \cap M_j| = 1$ for every $j$. (For odd $n$, vertex $n$ lies in no pair, so it is in no special set), Every special set has $|F| = m$, and there are $2^m$ of them.
\end{definition}
 We first confirm that these special sets form valid faces of the dominance complex $\mathcal{D}(P_n)$ by showing that their complements are dominating:
\begin{lemma}Every special set $F$ is a face of the dominance complex  $\mathcal{D}(P_n)$. \label{lem:every special set is a face}
\end{lemma}
\begin{proof}
As a special set $F$ contains exactly one vertex from each pair $M_j = \{2j-1,2j\}$ so the other one appears in the complement. Thus, every vertex of $P_n$ is either in $F^c$ or is adjacent to a vertex in $F^c$, which implies that $F^c$ is dominating.
\end{proof}
Having confirmed that these sets are faces of $\mathcal{D}(P_n)$, we now define the sign associated with each special set:
\begin{definition}[The sign]\label{def:sign}
For a special set $F$, let $\sigma(F) = \sum_{v \in F} v$, and let $\varepsilon(F) = (-1)^{\sigma(F)} \in \{+1 , -1\}$.
\end{definition}
For example ($n = 8$): $\varepsilon(\{1,3,5,7\}) = +1$ since $\sigma = 16$, and $\varepsilon(\{1,3,5,8\}) = -1$ since $\sigma = 17$.

Using these signs, we define a $\mathbb{K}$-linear functional  $T$ on $A_m$ as follows:
\begin{definition}[The functional $T$]\label{def:the functional T}
Let $T: A_m \to \mathbb{K}$  be the $\mathbb{K}$-linear map defined on the basis $\{x_F : F \in \mathcal{D}(P_n), |F| = m\}$ of $A_m$ by $T(x_F) = \varepsilon(F)$ if $F$ is special, and $T(x_F) = 0$ otherwise. Equivalently, for $u = \sum c_F x_F$, $T(u) = \sum_{F \text{ special}} \varepsilon(F) \cdot c_F$.\\
\end{definition}
With the functional $T$ established, we now show that it vanishes identically
on the image of the map $\cdot\ell: A_{m-1}\to A_m$.
  \begin{Proposition}
  For every $u$ in  $A_{m-1}$, $T(\ell \cdot u)$ = $0$.\label{prop:T vanishes on the image}
 \end{Proposition}
  \begin{proof}
      By linearity, it is enough to take $u = x_H$ with $H \in \mathcal{D}(P_n)$ $, |H| = m-1$. Multiplying $u = x_H$ by $\ell$, we get
      $\ell \cdot x_H = \sum_{v \notin H} x_{H \cup \{v\}},$
     where the summation is over $v \notin H$ with $H \cup \{v\} \in \mathcal{D}(P_n)$(terms with $v \in H$ vanish since $x_v^2 = 0$,  while any term for which $H \cup \{v\}$ fails to be a face vanishes in $A$).

    \item \textbf{Case A:} $H$ lies in no special set. Then no term is special, so $T(\ell \cdot x_H) = 0$.
    \item \textbf{Case B:} $H$ lies in a special set. Then $H \subseteq \bigcup M_j$ and meets each pair in at most one vertex. Since $|H| = m - 1$ and there are $m$ pairs, exactly one pair $M_r$ is disjoint from $H$. The special sets containing $H$ are $H \cup \{2r-1\}$ and $H \cup \{2r\}$. By Lemma~\ref{lem:every special set is a face} both are faces, so both appear in $\ell \cdot x_H$ with coefficient 1. Their vertex sums differ by 1, so their signs are opposite, and $T(\ell \cdot x_H) = \varepsilon - \varepsilon = 0$.
\end{proof}
Since every element in the image maps to zero under $T$, we now identify a specific element in the codomain $A_m$ having non-zero image under $T$, showing that no pre-image exists for it:
\begin{Proposition}\label{prop:an element outside the image}
Take $F_0 =\{1, 3, 5, \dots, 2m-1\}$ a special set of size $|F_0| = m$, having the associated monomial $x_{F_0}$ in $A_m$. Then $T(x_{F_0})\neq 0$, implying that $x_{F_0}$  does not lie in the image of the map $\cdot \ell : A_{m-1} \to A_m$.
\end{Proposition}
\begin{proof}
Since $F_0$ is a special set, we compute its vertex index sum:
\[
\sigma(F_0) = 1 + 3 + 5 + \dots + (2m-1) = m^2.
\]
Thus, evaluating the test functional yields:
\[
T(x_{F_0}) = (-1)^{\sigma(F_0)} = (-1)^{m^2} \neq 0.
\]
If $x_{F_0} = \ell \cdot u$ for some $u \in A_{m-1}$, then Proposition~\ref{prop:T vanishes on the image} would give $T(x_{F_0}) = 0$, which is a contradiction.
\end{proof}
Combining these results gives the failure of WLP in this case:
\begin{theorem}
For $n \ge 8$ and $m = \lfloor n/2 \rfloor$, the Artinian algebra $A_{P_n}$ associated to the dominance complex of the path $P_n$ satisfies the following:
\begin{enumerate}
    \item[(i)] $\dim_\mathbb{K} A_m \leqslant \dim_\mathbb{K} A_{m-1}$, and
    \item[(ii)] the map $\cdot \ell : A_{m-1} \to A_m$, is not surjective.
\end{enumerate}
Consequently, the map $\cdot\ell$ does not have maximal rank, so $A_{P_n}$ fails the weak Lefschetz property.
\end{theorem}
\begin{proof}
\noindent\emph{(i)} This is Proposition~\ref{prop:dimension inequality}.

\noindent\emph{(ii)} It follows from Proposition~\ref{prop:T vanishes on the image} and  Proposition~\ref{prop:an element outside the image}.
\end{proof}
\medskip

\section{Failure of the Weak Lefschetz Property for Dominance Complexes of Cycles}\label{sec:cycles}
In this section we show that the method of Sections~\ref{sec:structural tools}
and~\ref{sec:Failure of WLP} also works for the cycle $C_n$, which is
defined in Section~\ref{sec:basic definitions}. Throughout, $n\ge 10$,
$m=\lfloor n/2\rfloor$, and $A_{C_n}=A(\mathcal{D}(C_n))$. The degree $i$ component of $A_{C_n}$ is denoted by $A_i$. The proofs are the same as for paths, so we only state the differences:
$C_n$ has no end vertices, so missing end vertices (Type III gaps) and the
parameter $a$ do not occur.

\subsection{Similarities and differences}\label{subsec:cycle-tools}
Blocks, gaps and isolated vertices of a dominating set $B$ of $C_n$ (where the set $B$ is not equal to the vertex set $V$), are
defined as in Definition~\ref{def:blocks and gaps}, where ``consecutive'' is
read cyclically, so that $n$ is followed by $1$. Let $t$, $s_1$, $s_2$ and $b$
be as in Section~\ref{sec:structural tools}.

\medskip
\noindent\textbf{Similarities.} Definition~\ref{def:essential vertices} and
Lemma~\ref{lem:criterion for essential vertices} (essential vertices and their
criterion), the size relations of Remark~\ref{remark:size of relations}, and
Remark~\ref{rem:hilbert} hold for $C_n$ with the same proofs.

\medskip
\noindent\textbf{Differences.}
\begin{enumerate}
\item \emph{Shapes of gaps} (Lemma~\ref{lem:shapes of gaps}). Every gap is a
single gap (Type I) or a double gap (Type II), and there is no Type III, because
$C_n$ has no end vertices. The proof gives $|\Gamma|\le 2$.
\item \emph{Counting facts} (Lemma~\ref{lem:counting facts}).
\begin{description}
\item[L1] $t=s_1+2s_2$ (the path statement with $a=0$).
\item[L2] The number of blocks equals the number of gaps, namely $s_1+s_2$,
because blocks and gaps alternate around the cycle. (For paths it is $s_1+s_2+1$.)
\item[L3] $|B|\ge 2(\text{number of blocks})-b$
\end{description}

\item \emph{Essential vertices} (Lemma~\ref{lem:three kind of essential vertices}).
Parts (1) and (2) hold with the same proof, and Part (3) does not occur.
\item \emph{Bounds for $e(B)$} (Corollary~\ref{cor:bounds}). Parts (i) and (ii)
hold for $n\ge 4$. For (ii), the vertices $w-1$ and $w+2$ are different, since
they differ by $3$ and $n\ge 4$. Part (iv) becomes: if $e(B)=0$, then $b=0$ and
$s_2=0$.
\end{enumerate}

These differences are all that is needed to adapt the essential-vertex
argument of Section~\ref{sec:Failure of WLP} to cycles.

\begin{lemma}[Key Lemma for cycles]\label{lem:key-cycle}
Let $B$ be a dominating set of $C_n$ and let $e(B)$ denote the number of essential vertices of $B$.
\begin{enumerate}
    \item[(i)] If $n \ge 10$ is even and $|B| = \frac{n}{2} + 1$, then $e(B) \ge 1$.
    \item[(ii)] If $n \ge 13$ is odd and $|B| = \frac{n+3}{2}$, then $e(B) \ge 2$.
\end{enumerate}
\end{lemma}

\begin{proof}
The proof is the same as that of Lemma~\ref{lem:key lemma}, with the
differences described above.
\end{proof}
Using Lemma~\ref{lem:key-cycle}, we now prove the dimension inequality for cycles.

\vspace{1em}

\begin{Proposition}\label{prop:dim-ineq-cycle}
Let $n \ge 10$ and $m = \lfloor n/2 \rfloor$. Then $\dim_{\mathbb{K}} A_m \le \dim_{\mathbb{K}} A_{m-1}$.
\end{Proposition}

\begin{proof}
The proof is the same as that of Proposition~\ref{prop:dimension inequality}, with Lemma~\ref{lem:key-cycle} in place of Lemma~\ref{lem:key lemma}. The case $n = 11$ is treated separately, because the key Lemma~\ref{lem:key-cycle} does not apply. We compute
\[
D(C_{11},x) = 11x^4 + 99x^5 + 231x^6 + 253x^7 + 154x^8 + 55x^9 + 11x^{10} + x^{11}.
\]
Here $c = 6$, and $d_6 = 231 \le 253 = d_7$. Thus $d_c \le d_{c+1}$ holds directly.
\end{proof}
Combining the dimension inequality with the non-surjectivity of $\cdot\ell$ gives the failure of the WLP for cycles.
\begin{theorem}\label{thm:cycle}
For $n \ge 10$ and $m=\lfloor n/2\rfloor$, the Artinian algebra $A_{C_n}$ associated to the dominance complex of the cycle $C_n$ satisfies the following:
\begin{enumerate}
\item[(i)] $\dim_{\mathbb{K}} A_m\le\dim_{\mathbb{K}} A_{m-1}$, and
\item[(ii)] the map $\cdot \ell: A_{m-1}\to A_m$, is not surjective.
\end{enumerate}
Consequently, the map $\cdot\ell$ does not have maximal rank, so $A_{C_n}$ fails
the weak Lefschetz property.
\end{theorem}
\begin{proof}
\emph{Part (i).} This is Proposition~\ref{prop:dim-ineq-cycle}.

\noindent\emph{Part (ii).} The special sets of Definition~\ref{def:pairs and special set}
use only the edges $\{2j-1,2j\}$, which are edges of $C_n$. Hence
Lemma~\ref{lem:every special set is a face}, Definitions~\ref{def:sign}
and~\ref{def:the functional T}, and Propositions~\ref{prop:T vanishes on the image}
and~\ref{prop:an element outside the image} hold for $C_n$ with the same proofs. So $T$ vanishes on the image of $\cdot\ell$, while $T(x_{F_0})=(-1)^m\neq 0$ for
$F_0=\{1,3,\dots,2m-1\}$. Hence $x_{F_0}$ is not in the image of $\cdot\ell$, and $\cdot\ell$ is not
surjective.
\end{proof}
\begin{remark}
(Small cases). Computations in Macaulay2 show that $A_{C_n}$ has the WLP for $n = 3, 4, 5, 7$ and fails it for $n = 6, 8, 9$. For $n = 9$ the failure is a failure of injectivity ($h_4 = 81 > h_3 = 75$), so the dimension inequality of Theorem~\ref{thm:cycle} does not hold there. This is why the theorem starts at $n = 10$.
\end{remark}

\bibliographystyle{plain}
\bibliography{reference}

\vspace{2em}
\noindent\textbf{Samia Ashraf}\\
Department of Mathematics, Government College Women University, Sialkot, Pakistan\\
\textit{Email:} \texttt{samia.ashraf@gcwus.edu.pk}

\vspace{1.2em}
\noindent\textbf{Laiba Niab}\\
Department of Mathematics, Government College Women University, Sialkot, Pakistan\\
\textit{Email:} \texttt{laibaniab927@gmail.com}

\end{document}